\documentclass[12pt,a4paper]{article}

\usepackage[T1]{fontenc}
\usepackage{lmodern}
\usepackage{amsmath,amssymb,amsthm}
\usepackage{mathtools}
\usepackage[hmargin=26mm,vmargin=26mm]{geometry}
\usepackage{tikz}
\usetikzlibrary{arrows.meta}
\usepackage[hidelinks,hyperfootnotes=false]{hyperref}

\hypersetup{
  pdftitle={Ellipsoids maximize the probability of convex position},
  pdfauthor={Matthias Irlbeck and Zakhar Kabluchko}
}

\newtheorem{theorem}{Theorem}
\newtheorem{proposition}[theorem]{Proposition}
\newtheorem{lemma}[theorem]{Lemma}

\newcommand{\R}{\mathbb{R}}
\newcommand{\E}{\mathbb{E}}
\newcommand{\Prob}{\mathbb{P}}
\newcommand{\e}{\mathbf{e}}
\DeclareMathOperator{\conv}{conv}

\definecolor{ink}{HTML}{23394B}
\definecolor{sea}{HTML}{006F71}
\definecolor{clay}{HTML}{B14A22}
\definecolor{rulegray}{HTML}{697D8C}
\tikzset{
  illustration/.style={font=\small,line cap=round,line join=round,text=ink},
  body/.style={draw=ink,line width=.78pt,fill=ink!4},
  guide/.style={draw=rulegray,densely dashed,thin},
  pt/.style={draw=white,line width=.5pt,fill=ink},
  arr/.style={-{Stealth[length=4.5pt,width=4pt]},line width=.85pt}
}

\usepackage{xcolor}

\title{Ellipsoids maximize the probability of convex position}

\author{Matthias Irlbeck\textsuperscript{*} \and Zakhar Kabluchko\textsuperscript{\(\dagger\)}}
\date{December 31, 2026}

\begin{document}

\maketitle
\begingroup
\renewcommand{\thefootnote}{}
\footnotetext{\begin{tabular*}{.95\linewidth}{@{\extracolsep{\fill}}ll@{}}
    \textsuperscript{*}University of Hamburg, Germany. & \textsuperscript{\(\dagger\)}University of M\"unster, Germany.\\
    E-mail: \href{mailto:matthias.irlbeck@uni-hamburg.de}{\texttt{matthias.irlbeck@uni-hamburg.de}}. & E-mail: \href{mailto:zakhar.kabluchko@uni-muenster.de}{\texttt{zakhar.kabluchko@uni-muenster.de}}.
  \end{tabular*}}
\endgroup

\begin{abstract}
We pick $n$ points independently and uniformly at random from a convex body $K$ in $\R^d$. We show that, for every $d\geq 2$ and $n\geq d+2$, the probability that the points are in convex position is maximal if and only if $K$ is an ellipsoid.
\end{abstract}

\section{Introduction and statement of result}

Let $K\subseteq\R^d$ be a convex body, that is, a compact convex set with non-empty interior. Let $Z_1,\ldots,Z_n$ be independent random points uniformly distributed in $K$. We write
\[
  p_n(K):=\Prob(Z_1,\ldots,Z_n\text{ are in convex position}).
\]
The points are \emph{in convex position} if none of them lies in the convex hull of the remaining points. Equivalently, their convex hull has exactly $n$ vertices.

\smallskip
The probability $p_n(K)$ is invariant under nonsingular affine maps, that is, $p_n(F(K))=p_n(K)$ for every such map $F\colon\R^d\to\R^d$. Indeed, $F$ multiplies volumes by a constant factor, so $F(Z_1),\ldots,F(Z_n)$ are independent and uniform in $F(K)$. Since both $F$ and $F^{-1}$ preserve convex combinations, the two samples are in convex position simultaneously, and the claim follows.

\smallskip
Let $\mathbb B_d$ denote the closed unit ball in $\R^d$. Every ellipsoid is a nonsingular affine image of $\mathbb B_d$ and hence has the same probability of convex position as $\mathbb B_d$.

\smallskip
For fixed $d\geq 2$ and $n\geq d+2$, it is natural to ask which convex bodies $K\subseteq\R^d$ maximize $p_n(K)$. The next theorem, which is our main result, answers this question.

\begin{theorem}\label{main}
For every $d\geq 2$, $n\geq d+2$ and every convex body $K\subseteq\R^d$ we have
\[
  p_n(K)\leq p_n(\mathbb B_d).
\]
Equality holds if and only if $K$ is an ellipsoid.
\end{theorem}

For $n\leq d+1$ we have $p_n(K)=1$ for every $K$, since the sample points are almost surely affinely independent. This case is excluded from Theorem~\ref{main}.

\medskip
To put Theorem~\ref{main} into perspective, we briefly review the relevant literature, beginning with the planar case $d=2$. The study of $p_n(K)$ in the plane goes back to Sylvester's four-point problem~\cite{Syl}, posed in 1864. In its classical formulation, the problem reads as follows. Choose four points independently and uniformly at random from a planar convex body $K$. What is the probability that these points are the vertices of a convex quadrilateral? In our notation, this probability is precisely $p_4(K)$. Blaschke~\cite{Bl} proved that, for every planar convex body $K$,
\[
  \frac{2}{3}=p_4(T)\leq p_4(K)\leq p_4(\mathbb B_2)=1-\frac{35}{12\pi^2},
\]
where $T$ is any triangle and $\mathbb B_2$ is the unit disk. Moreover, equality on the left holds precisely for triangles and equality on the right precisely for ellipses.

Exact formulas for $p_n(K)$ are known for several planar convex bodies $K$ and arbitrary sample sizes $n$. For example, let $Q$ be a square or, more generally, any parallelogram. Valtr~\cite{Va95,Va} proved that, for every $n\geq 3$,
\[
  p_n(Q)=\frac{1}{(n!)^2}\binom{2n-2}{n-1}^{\!2}, \qquad p_n(T)=\frac{2^n(3n-3)!}{(2n)!\,((n-1)!)^3}.
\]
A formula for $p_n(\mathbb B_2)$ in the plane is due to Marckert~\cite{MaDisk}, who determined the full distribution of the number of vertices of the convex hull of $n$ independent uniform points in the disk.

Valtr~\cite{Va} asked whether, for every planar convex body $K$ and every $n\geq 4$,
\begin{equation}\label{eq:valtr}
  p_n(T)\leq p_n(K)\leq p_n(\mathbb B_2).
\end{equation}
See also Schneider~\cite[Problem~12.1.1]{Hand} and B\'ar\'any~\cite[Section~3]{Ba}. Marckert and Rahmani~\cite{MR} proved both inequalities in~\eqref{eq:valtr} for $n=5$. Theorem~\ref{main} settles the upper bound in~\eqref{eq:valtr} for every $n\geq 4$ and characterizes equality.

Concerning the asymptotic behaviour of $p_n(K)$ as $n\to\infty$, B\'ar\'any~\cite[Theorem~1]{Ba} proved that for every planar convex body $K$ of area one,
\[
  \lim_{n\to\infty} n^2 p_n(K)^{1/n}=\frac{e^2}{4}A(K)^3,
\]
where $A(K)$ is the largest affine perimeter of a convex body contained in $K$. For a planar convex body $L$ with $C^2$ boundary, the affine perimeter is $\int_{\partial L}\kappa^{1/3}\,ds$, where $\kappa$ is the curvature and $ds$ is the element of arc length. For the general definition and the uniqueness of the body attaining $A(K)$, see B\'ar\'any~\cite[Section~2 and Theorem~1]{Ba97}. Among bodies of fixed area, $A(K)$ is maximal precisely for ellipses; see~\cite[Proposition~3.4(i), $p=1$]{GHSW}. It follows that for each fixed planar convex body $K$ other than an ellipse, the ratio $p_n(K)/p_n(\mathbb B_2)$ decays exponentially as $n\to\infty$.

\medskip
We now turn to results valid in arbitrary dimension $d\geq 2$. In the first non-trivial case, $n=d+2$, the probability of convex position is closely related to the expected volume of a random simplex. To see this, let $P_m=\mathrm{conv}(Z_1,\ldots,Z_m)$ be the convex hull of $m$ independent uniform points in $K$ and let $f_0(P_m)$ denote its number of vertices. Since $P_{d+2}$ has either $d+1$ or $d+2$ vertices almost surely, we have
\[
  p_{d+2}(K)=\E f_0(P_{d+2})-(d+1) =1-(d+2)\frac{\E|P_{d+1}|}{|K|},
\]
where $|\cdot|$ denotes $d$-dimensional volume and the second equality follows from Efron's identity~\cite{Ef} (see also Section~\ref{base}). Thus, among convex bodies of a given volume, maximizing $p_{d+2}(K)$ is equivalent to minimizing the expected volume of the random simplex $P_{d+1}$.

Kingman~\cite{Ki} conjectured that, among all convex bodies $K$ of a given volume, the expected volume of the random simplex $P_{d+1}$ is minimized when $K$ is a Euclidean ball (see also~\cite[p.~525]{Gr}). Groemer~\cite[Corollary~1]{Gr} confirmed this conjecture and showed that the minimizers are precisely the ellipsoids.  In fact, Groemer established the more general result that, for every real $r\geq 1$, the moment $\E[|P_{d+1}|^r]$ is minimized, among all convex bodies of a given volume, precisely when $K$ is an ellipsoid. The case $n=d+2$ of Theorem~\ref{main} is therefore an immediate consequence of Groemer's result and was explicitly stated by him in~\cite[Corollary~2]{Gr}. More generally, Groemer~\cite{Gr74} proved that, among bodies of given volume, ellipsoids minimize $\E|P_m|$ for every $m\geq d+1$. By Efron's identity they therefore maximize $\E f_0(P_n)$ for every $n\geq d+2$. Reitzner~\cite[p.~182]{Re} asked whether ellipsoids also maximize $\E f_j(P_n)$ for $1\leq j\leq d-1$, where $f_j(P_n)$ denotes the number of $j$-dimensional faces of $P_n$.

Concerning the asymptotic behaviour of $p_n(K)$, B\'ar\'any~\cite{Ba01} showed that, for every fixed $d\geq 2$,
\[
  p_n(K)^{1/n}\asymp_d n^{-2/(d-1)}
\]
as $n\to\infty$, uniformly over all convex bodies $K\subseteq\R^d$. Moreover,  B\'ar\'any~\cite[Section~3, Eq.~(3.1)]{Ba} conjectured that, for every $d\geq 2$, there exists a constant $c_d>0$ depending only on $d$ such that, for every convex body $K\subseteq\mathbb{R}^d$,
\[
  \lim_{n\to\infty} n^{\frac{2}{d-1}}p_n(K)^{1/n} = c_d\,\frac{A(K)^{\frac{d+1}{d-1}}}{\operatorname{Vol}_d(K)},
\]
where $A(K)$ denotes the maximal affine surface area of a convex body contained in $K$. Recall that $c_2=e^2/4$. Two independent proofs of this conjecture have recently been proposed in~\cite{Tamez} and~\cite[Theorem~1.1]{DAmbrosio}. Observe that B\'ar\'any's conjecture would yield an asymptotic counterpart of Theorem~\ref{main}. Indeed, after scaling $K$ so that $|K|=|\mathbb B_d|$, we would obtain
\[
  \lim_{n\to\infty} \left(\frac{p_n(K)}{p_n(\mathbb B_d)}\right)^{1/n} = \left(\frac{A(K)}{A(\mathbb B_d)}\right)^{\frac{d+1}{d-1}} \leq 1,
\]
where the inequality follows from the affine isoperimetric inequality, with equality if and only if $K$ is an ellipsoid, see~\cite[Proposition~3.4~(i)]{GHSW}. In particular, for every fixed convex body $K$ which is not an ellipsoid, B\'ar\'any's conjecture would imply that the ratio $p_n(K)/p_n(\mathbb B_d)$ tends to zero exponentially fast as $n\to\infty$.  B\'ar\'any and F\"uredi~\cite{BF} obtained upper and lower bounds on $p_n(\mathbb B_d)$ for $n$ growing with $d$.

Several exact values of $p_{d+2}(K)$ are known from computations of the mean volume of a random simplex. Kingman~\cite{Ki} determined $p_{d+2}(\mathbb B_d)$ in every dimension. For a tetrahedron $T_3$, the results of Buchta and Reitzner~\cite{BR} and of Mannion~\cite{Man} give
\[
  p_5(T_3)=1-5\left(\frac{13}{720}-\frac{\pi^2}{15015}\right).
\]
Zinani~\cite{Zi} obtained the corresponding mean volume for the cube. Beck's computations~\cite[Tables~4.4--4.6]{BeTh} yield $p_{d+2}(K)$ for the regular octahedron (the three-dimensional cross-polytope), the four-dimensional cube and simplices in dimensions four, five and six, among other examples. See also Beck~\cite{Be}.

\medskip
To the best of our knowledge, the inequality $p_n(K)\leq p_n(\mathbb B_d)$ settled in Theorem~\ref{main} remained open for all $n\geq d+3$, with the sole exception of the planar case $n=5$, settled by Marckert and Rahmani~\cite{MR}.

\subsection{Steiner symmetrization}\label{steinerdef}

\begin{figure}[!tb]
  \centering
  \begin{tikzpicture}[illustration,x=1.36cm,y=.89cm]
    \path[body] (-2,-.4)--(-1,1.65)--(0,2.1)--(1,1.55)--(2,-.05) --(1,-.3)--(0,-.4)--(-1,-.45)--cycle;
    \path[body] (3.6,0)--(4.6,1.05)--(5.6,1.25)--(6.6,.925)--(7.6,0) --(6.6,-.925)--(5.6,-1.25)--(4.6,-1.05)--cycle;
    \foreach \h in {0,5.6}{
      \draw[guide] (\h-2.23,0)--(\h+2.23,0) node[right] {$e^\perp$};
    }
    \node at (0,2.51) {$K$};
    \node at (5.6,1.70) {$S_e K$};
    \foreach \x/\c/\w in {-1/.6/1.05,0/.85/1.25,1/.625/.925}{
      \foreach \h/\k in {0/\c,5.6/0}{
        \draw[sea,line width=1.55pt] (\h+\x,\k-\w)--(\h+\x,\k+\w);
      \filldraw[pt,fill=clay] (\h+\x,\k) circle (2.65pt);
    }
  }
  \draw[clay,arr] (.16,.85)--(.16,0) node[midway,right] {$c(x)$};
  \draw[ink,thin] (5.74,0)--(5.86,0) (5.8,0)--(5.8,1.25) (5.74,1.25)--(5.86,1.25);
  \node[right] at (5.8,.625) {$w(x)$};
  \draw[ink,arr] (2.32,.82)--(3.28,.82);
  \foreach \h/\k in {0/-.4,5.6/-1.25}{
    \draw[guide] (\h,\k)--(\h,-1.43) node[below] {$x$};
  }
\end{tikzpicture}
  \caption{Three corresponding chords $K(\cdot)$ are highlighted. The midpoint above $x$ moves down by $c(x)$ while the chord keeps its length $2w(x)$.}
  \label{fig:steiner}
\end{figure}
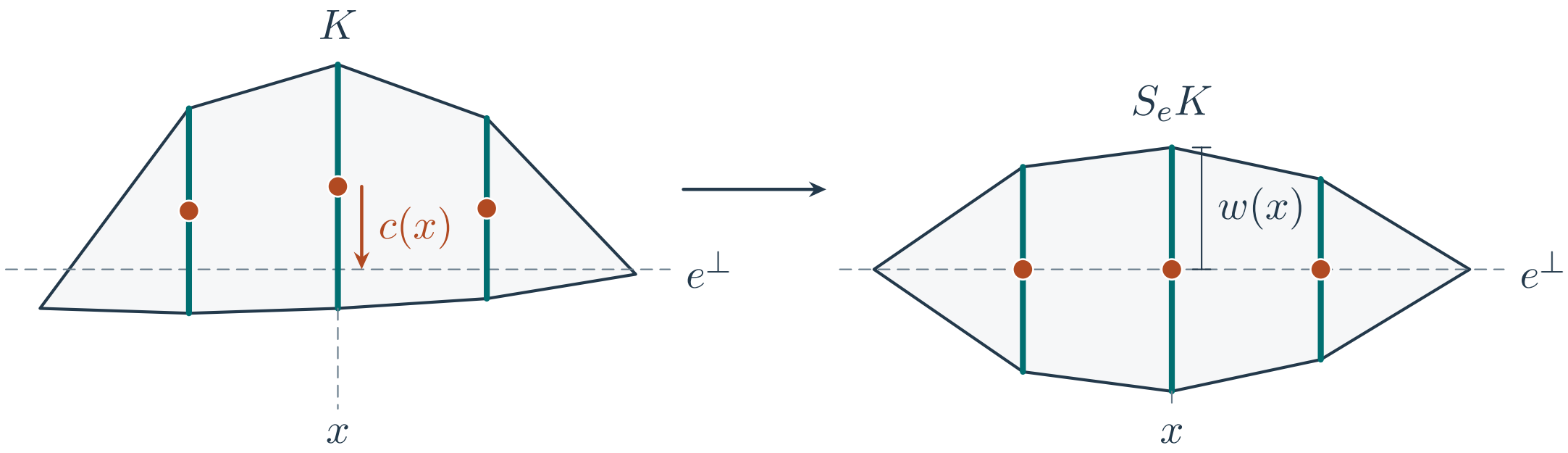

Attacking this problem is classically done by looking at the \emph{Steiner symmetral} of the convex body $K\subseteq \R^d$ in question and our argument here will do the same. To define it, we first fix a unit vector $e$ and for now we can think of it as pointing vertically upwards. We write $(x,y)$ for the point $x+ye$, where $x\in e^\perp$ and $y\in\R$. We call $y$ the \emph{height} of the point and throughout when we speak of the projection of a point $(x,y)$, we mean its orthogonal projection $\pi(x,y)=x$ onto $e^\perp$ for the direction $e$ under consideration. We further let $D$ be the interior of $\pi K$ in $e^\perp$. For $x\in\pi K$, we write $K(x)$ for the interval of heights on the vertical chord of $K$ above $x$, that is,
\[
  K(x):=\{y:(x,y)\in K\}=[c(x)-w(x),c(x)+w(x)].
\]
Thus the vertical chord above $x$ has midpoint height $c(x)$ and length $2w(x)$. Moving each chord vertically until its midpoint lies in $e^\perp$ gives the Steiner symmetral $S_e K$ of $K$ as
\[
  S_e K=\{(x,y):x\in\pi K,\ -w(x)\leq y\leq w(x)\}.
\]
To get a better grasp of the Steiner symmetral, it is best to visualize it and see Figure~\ref{fig:steiner} for an example.

\noindent We will deduce Theorem~\ref{main} from the following result.

\begin{proposition}\label{steiner}
For every $d\geq2$, $n\geq d+2$, every convex body $K\subseteq\R^d$ and every unit vector $e$ we have
\[
  p_n(K)\leq p_n(S_e K).
\]
Equality holds if and only if the midpoints $(x,c(x))$ of the vertical chords of $K$ above $x\in D$ all lie in a common affine hyperplane.
\end{proposition}

Equivalently, equality holds if and only if the function $c$ is affine on $D$. Indeed, a hyperplane containing $\{(x,c(x)):x\in D\}$ projects onto all of $e^\perp$, since $D$ has non-empty interior. It is therefore of the form $\{(x,h(x)):x\in e^\perp\}$ for an affine function $h$. If $c$ is affine on $D\subseteq e^\perp$, we let $h:e^\perp\to\R$ be its affine extension. The nonsingular affine map $F(x,y)=(x,y-h(x))$ takes the interior of $K$ onto the interior of $S_e K$, as is clear from the description of the chords above $D$. Taking closures gives $F(K)=S_e K$, so equality follows by affine invariance.

\subsection{Idea of the proof}\label{idea}

The approach via Steiner symmetrization goes back to Blaschke~\cite{Bl} ($d=2$, $n=4$) and Groemer~\cite{Gr} ($n=d+2$). Since suitably chosen Steiner symmetrizations of $K$ converge to a ball, the inequality in Theorem~\ref{main} follows from Proposition~\ref{steiner}. In the equality case, each symmetral is an affine image of $K$ and, by compactness, so is the limiting ball. Following ideas of Groemer~\cite{Gr}, we slide the vertical chords of $K$ past $S_e K$ all the way to the reflection of $K$ in $e^\perp$. This places $S_e K$ ($t=0$) halfway between $K$ ($t=1$) and its reflection ($t=-1$), see Section~\ref{moving}.

For $n=d+2$, the probability $1-p_{d+2}(K_t)$ is proportional to the expected volume of the simplex spanned by $d+1$ independent uniform points in $K_t$. Under a suitable coupling, the signed volume of this simplex is affine in $t$. Its expected absolute volume is therefore convex and, by reflection symmetry, even, so it is minimized at $t=0$ (Section~\ref{base}). For $n\geq d+3$, however, the expected volume of the convex hull of $n-1$ points determines only the expected number of vertices of the convex hull of all $n$ points~\cite{Ef}, which no longer determines $p_n(K_t)$.

As in the planar five-point proof of Marckert and Rahmani~\cite{MR}, we condition on the projections of the $n$ points onto $e^\perp$.  (The comparison under Steiner symmetrization for fixed projections already appears in Marckert~\cite[Proposition~7]{Ma} for $d=2$ and $n=4,5$.) Moving the chords preserves their lengths and hence the distribution of the projections. We may therefore fix distinct projections and consider the volume $W(t)$ of the set of height vectors giving convex position. One goal is to prove that $W(t)^{1/n}$ is concave on $[-1,1]$ (Lemma~\ref{pointwise}). Since $W(-1)=W(1)$ by reflection, we will obtain $W(0)\geq W(1)$.

For fixed projections, points above vertices of the projected hull are automatically vertices. Each remaining point is a vertex precisely when it lies strictly \emph{above} ($+$) or \emph{below} ($-$) the convex hull of the other points. Each choice of signs gives a convex set of height vectors, so that $W(t)$ is a sum of volumes of convex sets. Applying the Brunn--Minkowski inequality to each set separately would give too weak a bound in general, since reflection reverses all signs and the corresponding sets may have different volumes.

Our key idea is to \emph{forget one height}. Choose a point whose projection is not a vertex of the projected hull. Given any configuration of the remaining $n-1$ points in convex position in the interior of $K_t$, we can reinsert the missing point either just above or just below their convex hull without changing any of the other signs. Thus changing one sign leaves the projection of the corresponding set of height vectors onto the remaining $n-1$ coordinates unchanged. This observation allows us to prove a Brunn--Minkowski inequality for the sum of the volumes by induction on the number of signs. This will then yield us the desired concavity of $W(t)^{1/n}$.

Forgetting one height also allows us to prove the strictness part of the main theorem. Indeed, the common rate at which the two groups (corresponding to the two sign types) gain volume is precisely the volume of height vectors giving convex position for the remaining $n-1$ points. Comparing these rates at different parameter values allows us to pass the strictness from $n-1$ to $n$ points, starting with the case $n=d+2$ (Section~\ref{strict}).

\subsection{Tools and basic properties from convex geometry}\label{tools}

We collect a few standard facts from convex geometry that we are going to use. A proof of the following basic continuity result can be found in Schneider~\cite[Theorem~1.5.3]{Sch}.

\begin{lemma}\label{cont}
A real-valued convex or concave function on an open convex subset of $\R^d$ is continuous.
\end{lemma}

For a measurable subset $A$ of a Euclidean space, we write $|A|$ for its Lebesgue measure in that space. For $A_1,A_2\subseteq\R^d$ and $r\in\R$ we write $A_1+A_2:=\{a_1+a_2:a_1\in A_1,\,a_2\in A_2\}$ and $rA:=\{ra:a\in A\}$. For the following inequality, see Schneider~\cite[Section~7.1, p.~374, following~(7.6)]{Sch}.\nopagebreak

\begin{lemma}[Brunn--Minkowski]\label{bm}
For non-empty bounded open convex sets $A_1,A_2\subseteq\R^d$ and $0\leq t\leq1$,
\[
  |(1-t)A_1+tA_2|^{1/d}\geq (1-t)|A_1|^{1/d}+t|A_2|^{1/d}.
\]
\end{lemma}

 For a non-empty compact set $A\subseteq\R^d$ and $\varepsilon\geq0$, the set $A+\varepsilon \mathbb B_d$ consists of all points at distance at most $\varepsilon$ from $A$. The \emph{Hausdorff metric} on the non-empty compact subsets of $\R^d$ assigns to $A_1$ and $A_2$ the smallest $\varepsilon\geq0$ for which
\[
  A_1\subseteq A_2+\varepsilon \mathbb B_d \qquad\text{and}\qquad A_2\subseteq A_1+\varepsilon \mathbb B_d.
\]
For the continuity of volume in the Hausdorff metric, see Schneider~\cite[Theorem~1.8.20]{Sch}.\nopagebreak

\begin{lemma}\label{volcont}
If non-empty compact convex sets $A_j$ converge in the Hausdorff metric to a non-empty compact set $A$, then $|A_j|\to|A|$.
\end{lemma}

We also recall that a bounded convex set and its closure have the same volume, and that every convex body is the closure of its interior. Both facts follow readily from Schneider~\cite[Lemma~1.1.9]{Sch}.

For the following approximation result, see Schneider~\cite[Theorem~10.3.2]{Sch}.\nopagebreak

\begin{lemma}\label{ballapprox}
For every convex body $K\subseteq\R^d$ there is a sequence of convex bodies $H_1, H_2,\ldots$, each obtained from $K$ by finitely many Steiner symmetrizations, converging in the Hausdorff metric to a ball.
\end{lemma}

\subsection{Moving the chords}\label{moving}

The following is one of the central tricks that we will use for the proof. We continue moving the chords past the centred position until we reach the reflection of $K$ in $e^\perp$. This puts $S_e K$ halfway between two bodies with the same probability of convex position, so that a midpoint inequality will give the comparison we want.

More formally, for $-1\leq t\leq1$ let $K_t$ be the set with projection $\pi K$ and chords
\begin{equation}\label{motion}
  K_t(x)=[t c(x)-w(x),t c(x)+w(x)].
\end{equation}
Thus $K_1=K$, $K_0=S_e K$ and $K_{-t}$ is the reflection of $K_t$ in $e^\perp$. Each $K_t$ is compact and convex. To convince ourselves of this, we take all pairs of points $(x,y)\in K$ and $(x,z)\in K_{-1}$ with the same projection. They form a compact convex set of triples $(x,y,z)$, whose image under
\[
  (x,y,z)\longmapsto \big(x,\tfrac{1+t}{2}y+\tfrac{1-t}{2}z\big)
\]
is precisely $K_t$. Since the chord above $x$ has length $2w(x)$ for every $t$, Fubini's theorem gives
\[
  |K_t|=\int_{\pi K}2w(x)\,dx=|K|=:V>0.
\]

The function $x\mapsto c(x)-w(x)$ giving the lower endpoint of $K(x)$ is also convex. To see this we note that the segment joining any two lower endpoints lies in $K$, so at each intermediate $x$ it lies on or above the lower endpoint of $K(x)$. Similarly, the function $x\mapsto c(x)+w(x)$ giving the upper endpoint is concave. Hence $c(\cdot)$ and $w(\cdot)$ are continuous on $D$ by Lemma~\ref{cont}. Moreover, $w$ is non-negative, concave and positive somewhere, so it is positive throughout $D$. It follows that
\[
  \operatorname{int}K_t =\{(x,y):x\in D,\ t c(x)-w(x)<y<t c(x)+w(x)\}.
\]

\section{The case of \texorpdfstring{$d+2$}{d+2} points}\label{base}

We first prove Proposition~\ref{steiner} for $d+2$ points, following ideas of Groemer~\cite[Lemma~3]{Gr}. The strict inequality for directions in which the midpoint function is not affine will serve as the starting point of our induction on the sample size in Section~\ref{strict}.

Almost surely the convex hull of $d+2$ independent uniform points in $K_t$ has dimension $d$ and hence at least $d+1$ vertices. Consequently at most one of the points lies in the convex hull of the others. By symmetry, the probability that there is such a point is $d+2$ times the probability that it is the last one. Conditional on the first $d+1$ points, the last point falls in the simplex they span with probability equal to its volume divided by $V$. Thus, writing $\Delta(t)$ for the \emph{signed volume} of this simplex (its volume with a sign determined by the orientation of the ordered vertices), we obtain as already foreshadowed in the introduction
\begin{equation}\label{simplex}
  1-p_{d+2}(K_t)=\frac{d+2}{V}\,\E|\Delta(t)|.
\end{equation}
The following result is Proposition~\ref{steiner} for the least possible number of points $n=d+2$.
\begin{lemma}\label{basecase}
We have $p_{d+2}(K)\leq p_{d+2}(S_eK)$, with strict inequality if and only if $c$ is not affine on $D$.
\end{lemma}

\begin{proof}
We first prove the inequality without any assumption on $c$. By~\eqref{simplex}, the inequality $p_{d+2}(K)\leq p_{d+2}(S_eK)$ is equivalent to
\[
  \E|\Delta(0)|\leq \E|\Delta(1)|.
\]
Recall that $|\Delta(t)|$ is the volume of the simplex spanned by $d+1$ independent uniform points in $K_t$. We will follow the same $d+1$ points as we move the vertical chords of $K_0$ to obtain $K_t$. To do that, we translate the chord above each $x$ by $t c(x)$ in direction $e$, as in~\eqref{motion}. We couple the samples in the different bodies $K_t$ as follows. We pick $d+1$ independent uniform points $(X_j,Y_j)$ in $K_0$ and use
\[
  (X_j,Y_j+t c(X_j)),\qquad 1\leq j\leq d+1,
\]
as our points in $K_t$. These are indeed $d+1$ independent uniform points in $K_t$. Uniformity follows from Fubini's theorem, since the map $(x,y)\mapsto(x,y+t c(x))$ takes $K_0$ onto $K_t$ and acts on each vertical chord by a translation, thus preserving the volume.

The signed random volume of the simplex spanned by the points $(X_j,Y_j+t c(X_j))$, $1\leq j\leq d+1$, is then given by
\[
  \Delta(t)=\frac1{d!}
  \det\begin{pmatrix}
    1&X_1^{\mathsf T}&Y_1+t c(X_1)\\
    \vdots&\vdots&\vdots\\
    1&X_{d+1}^{\mathsf T}&Y_{d+1}+t c(X_{d+1})
  \end{pmatrix}.
\]
Only the last column depends on $t$, and this dependence is affine. By linearity of the determinant in its last column, we therefore have
\[
  \Delta(t)=\frac{1-t}{2}\Delta(-1)+\frac{1+t}{2}\Delta(1).
\]
Setting $t=0$ and applying the triangle inequality gives
\begin{equation}\label{abs}
  2|\Delta(0)|\leq |\Delta(-1)|+|\Delta(1)|.
\end{equation}
Since $K_{-1}$ is the reflection of $K_1$ in $e^\perp$ and reflections preserve volume, $|\Delta(-1)|$ and $|\Delta(1)|$ have the same distribution. Taking expectations in~\eqref{abs} therefore gives
\[
  2\E|\Delta(0)| \leq \E|\Delta(-1)|+\E|\Delta(1)| =2\E|\Delta(1)|.
\]
It now follows from~\eqref{simplex} that
\[
  p_{d+2}(K)=p_{d+2}(K_1)\leq p_{d+2}(K_0)=p_{d+2}(S_eK).
\]

If $c$ is affine on $D$, equality follows from the argument in Section~\ref{steinerdef}.

It remains to show that $p_{d+2}(K)<p_{d+2}(S_e K)$ whenever $c$ is not affine on $D$. For this it suffices to show that \eqref{abs} is strict with positive probability. Since $2\Delta(0)=\Delta(-1)+\Delta(1)$, the triangle inequality in~\eqref{abs} reads
\[
  |\Delta(-1)+\Delta(1)|\leq|\Delta(-1)|+|\Delta(1)|.
\]
It is strict precisely when $\Delta(-1)$ and $\Delta(1)$ have opposite signs, that is, when the simplex changes orientation. We will first exhibit a configuration of $d+1$ points for which this happens and then appeal to continuity. See also Figure~\ref{fig:flat}.

\begin{figure}[!tb]
  \centering
  \begin{tikzpicture}[illustration,x=1.06cm,y=1.02cm]
    \draw[guide] (-2.28,0)--(11.9,0) node[right] {$e^\perp$};
    \foreach \h/\t in {0/-1,4.78/0,9.56/1}{
      \begin{scope}[shift={(\h,0)}]
        \path[body] (-2,0)--(0,\t+1)--(2,0)--(0,\t-1)--cycle;
        \ifnum\t=0 \draw[guide] (-2,0)--(2,0); \fi
        \foreach \z/\w in {-1/.5,0/1,1/.5}{
          \draw[sea!80,line width=.95pt] (\z,{\t*\w-\w})--(\z,{\t*\w+\w});
        }
        \draw[clay,line width=1.15pt,fill=clay!18]
          (-1,.5*\t)--(0,\t)--(1,.5*\t)--cycle;
        \foreach \z/\w in {-1/.5,0/1,1/.5} \filldraw[pt,fill=clay] (\z,{\t*\w}) circle (2.65pt);
        \ifnum\t=-1 \node at (0,.5) {$t=-1$};\fi
        \ifnum\t=0 \node at (0,-1.47) {$t=0$};\fi
        \ifnum\t=1 \node at (0,-.5) {$t=1$};\fi
      \end{scope}
    }
  \end{tikzpicture}
  \caption{A triangle changes orientation as we move the chords. We follow the three midpoints. The middle point starts below the line through the other two, lies on it at $t=0$ and ends up above it.}
  \label{fig:flat}
\end{figure}
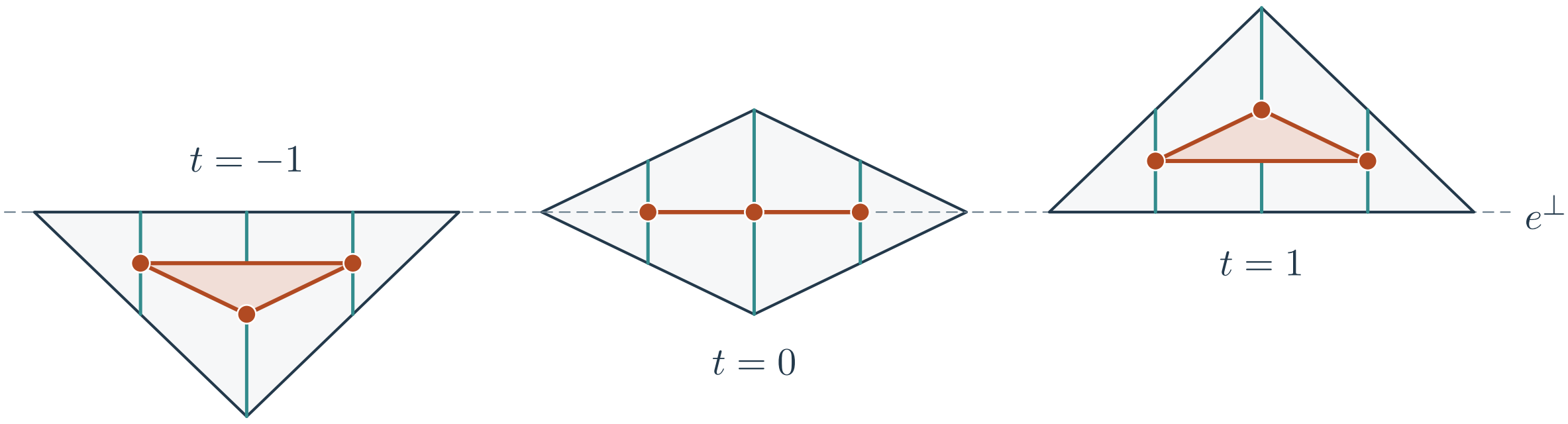

Suppose that $c$ is not affine on $D$. As observed after Proposition~\ref{steiner}, the midpoints $(x,c(x))$, $x\in D$, of the vertical chords of $K$ do not all lie in a common affine hyperplane. We can therefore choose $x_1,\ldots,x_{d+1}\in D$ such that the $d+1$ midpoints
\[
  (x_1,c(x_1)),\ldots,(x_{d+1},c(x_{d+1}))
\]
are affinely independent.

We now take $(X_j,Y_j)=(x_j,0)$ for $1\leq j\leq d+1$. At $t=0$ all $d+1$ points lie in the hyperplane $e^\perp$, so $\Delta(0)=0$. At $t=1$ the $j$-th point is $(x_j,c(x_j))$, the midpoint of the vertical chord of $K$ above $x_j$. By our choice of $x_1,\ldots,x_{d+1}$, these midpoints are affinely independent and hence span a simplex of positive $d$-dimensional volume. Thus $\Delta(1)\ne0$. At $t=-1$ we obtain the reflection of this simplex in $e^\perp$, so $\Delta(-1)=-\Delta(1)$. In particular,
\[
  2|\Delta(0)|=0<2|\Delta(1)|=|\Delta(-1)|+|\Delta(1)|,
\]
which proves that~\eqref{abs} is strict for this configuration.

Since $c$ is continuous on $D$, both $\Delta(-1)$ and $\Delta(1)$ depend continuously on the sampled points in the interior of $K_0$. Moreover, each $(x_j,0)$ lies in the interior of $K_0$, since $x_j\in D$ and $w(x_j)>0$. Hence $\Delta(-1)$ and $\Delta(1)$ still have opposite signs whenever the sampled points are sufficiently close to the chosen ones. This event has positive probability, which proves that $p_{d+2}(K)<p_{d+2}(S_eK)$.
\end{proof}

\section{Convex position for fixed projections}\label{signs}

For $n>d+2$, the analogue of the right-hand side of~\eqref{simplex} with $n-1$ points spanning the hull gives the expected \emph{number} of points in the convex hull of the others. We are after the probability that this number is zero. We will therefore keep track of all $n$ points at once.

Recall that $D$ is the interior of $\pi K$ in $e^\perp$ and that for $-1\leq t\leq1$ the body $K_t$ has chords $K_t(x)=[t c(x)-w(x),t c(x)+w(x)]$. We write $V=|K|$ for the common volume of the bodies $K_t$. Let $Z_1,\ldots,Z_n$ be independent uniform points in $K_t$ and write $Z_j=(X_j,Y_j)$, where $X_j=\pi Z_j$ and $Y_j$ is the height of $Z_j$. By Fubini's theorem, each $X_j$ has density $2w(x)/V$ on $D$, independently of $t$. Thus the projections are almost surely distinct and lie in $D$.

It will be very useful for us to fix distinct $x_1,\ldots,x_n\in D$ and then only look at the corresponding heights that yield convex position. Given $X_j=x_j$ for all $j$, the heights $Y_1,\ldots,Y_n$ are independent and $Y_j$ is uniform on $K_t(x_j)$. Thus the height vector is uniform on the box $\prod_{j=1}^n K_t(x_j)$. We write $W(t;x_1,\ldots,x_n)$, or sometimes simply $W(t)$, for the $n$-dimensional volume of the set of height vectors $(y_1,\ldots,y_n)$ for which the points $(x_1,y_1),\ldots,(x_n,y_n)$ lie in the interior of $K_t$ and are in convex position. The set of such configurations is open, since each point has positive distance both from the boundary of $K_t$ and from the convex hull of the others.

Since the boundary of the box has volume zero, the conditional probability of convex position is $W(t)/\prod_{j=1}^n 2w(x_j)$. When we multiply this probability by the joint density $\prod_{j=1}^n(2w(x_j)/V)$ of the projections, the chord lengths cancel. Integrating gives
\begin{equation}\label{fubini}
  p_n(K_t)=\frac{1}{V^n}\int_{D^n} W(t;x_1,\ldots,x_n)\,dx_1\cdots dx_n .
\end{equation}
The following lemma shows that centring the chords cannot decrease the conditional probability of convex position for any fixed choice of distinct projections.

\begin{lemma}\label{pointwise}
For every choice of distinct $x_1,\ldots,x_n\in D$, the function $t\mapsto W(t)^{1/n}$ is even (i.e., $W(-t)=W(t)$ for all $t\in[-1,1]$) and concave on $[-1,1]$. In particular,
\[
  W(t)\leq W(0),\qquad -1\leq t\leq1.
\]
\end{lemma}

Taking $t=1$ and integrating in~\eqref{fubini} will then give $p_n(K)\leq p_n(S_e K)$. We first need some more ingredients and then prove Lemma~\ref{pointwise} in Section~\ref{pointwiseproof}.

\subsection{Points above or below the convex hull of the others}\label{above}

We still keep our $x_1,\ldots,x_n\in D$ fixed and distinct and consider arbitrary heights $y_1,\ldots,y_n\in\R$ and ask when the points $(x_1,y_1),\ldots,(x_n,y_n)$ are in convex position. Put
\[
  P:=\conv\{x_1,\ldots,x_n\},\qquad I:=\{i\in \{1,\ldots, n\}:x_i\text{ is not a vertex of }P\}.
\]
If $i\notin I$, then $(x_i,y_i)$ is automatically a vertex, since a convex combination expressing it in terms of the other points would project to one for $x_i$.

Now fix $i\in I$. Since $x_i$ is not a vertex of $P$, we can write it as a convex combination of the other projections, that is,
\[
  x_i=\sum_{j\ne i}\lambda_j x_j
\]
for some weights $\lambda_j\geq0$ satisfying $\sum_{j\ne i}\lambda_j=1$. In general, there may be many such choices of weights. For each of them, taking the corresponding convex combination of the sample points gives
\[
  \sum_{j\ne i}\lambda_j(x_j,y_j) =\left(x_i,\sum_{j\ne i}\lambda_j y_j\right).
\]
We let $H_i(y)$ be the set of heights at which the vertical line through $x_i$ meets the convex hull of the points $(x_j,y_j)$ with $j\ne i$. Thus, for $y=(y_1,\ldots,y_n)$,
\[
  H_i(y):=\{s\in\R:(x_i,s)\in\conv\{(x_j,y_j):j\ne i\}\}.
\]
By the preceding observation, the elements of $H_i(y)$ are precisely the weighted averages
\begin{equation}\label{weights}
  \sum_{j\ne i}\lambda_j y_j,\qquad \text{where }\quad \sum_{j\ne i}\lambda_j x_j=x_i,\quad \sum_{j\ne i}\lambda_j=1,\quad \lambda_j\geq0.
\end{equation}
Since $i\in I$, there is at least one such choice of weights. Thus $H_i(y)$ is non-empty and, by compactness and convexity of the hull, it is a closed interval, possibly a single point. The point $(x_i,y_i)$ is a vertex of the convex hull of the $n$ points $(x_j,y_j)$ if and only if $y_i$ lies strictly above $H_i(y)$ (sign $+$) or strictly below it (sign $-$).

The key point is that the projections $x_1,\ldots,x_n$ alone determine which weights $(\lambda_j)_{j\ne i}$ we can use in~\eqref{weights} to express $x_i$ as a convex combination of the other projections. For every such choice of weights, sign $+$ requires $y_i>\sum_{j\ne i}\lambda_j y_j$ and sign $-$ requires the reverse strict inequality. Thus prescribing a sign amounts to imposing strict linear inequalities on the heights.

For $\sigma\in\{+,-\}^I$, denote by $C_\sigma(t)$ the set of height vectors in the open chords for which each $i\in I$ has sign $\sigma_i$. Or, more formally, identifying $+$ and $-$ with $1$ and $-1$, respectively, we put
\[
  C_\sigma(t):=\left\{ (y_1,\ldots,y_n)\in\prod_{j=1}^n\operatorname{int} K_t(x_j) \,\middle|\, \sigma_i\Bigl(y_i-\sum_{j\ne i}\lambda_j y_j\Bigr)>0 \right\},
\]
where the inequality must hold for every $i\in I$ and every choice of weights in~\eqref{weights} for that $i$. These sets are disjoint and we can express the quantity that we are currently after as
\begin{equation}\label{sum}
  W(t)=\sum_{\sigma\in\{+,-\}^I}|C_\sigma(t)|.
\end{equation}
When $I$ is empty there is just one set, the product of the open chords. We will see that these $C_\sigma(t)$ have quite nice properties, starting with the following basic observations.

\begin{lemma}\label{signsets}
For each $\sigma\in\{+,-\}^I$ and $t\in[-1,1]$, the set $C_\sigma(t)$ is open and convex. Moreover, for $t,u\in[-1,1]$ and $0\leq\lambda\leq1$,
\begin{equation}\label{interp}
  (1-\lambda)C_\sigma(t)+\lambda C_\sigma(u) \ \subseteq\ C_\sigma((1-\lambda)t+\lambda u).
\end{equation}
\end{lemma}

\begin{proof}
If we change each height by at most $\varepsilon$, every weighted average in~\eqref{weights} changes by at most $\varepsilon$. The same is therefore true of both endpoints of $H_i(y)$. Consequently, a height strictly above or below its interval stays on the same side under sufficiently small perturbations. Thus, for each $i\in I$, the set of height vectors $y\in\R^n$ for which point $i$ has the prescribed sign $\sigma_i$ is open. Intersecting these finitely many open sets with the product of the open chords shows that $C_\sigma(t)$ is open.

To prove~\eqref{interp}, take $y\in C_\sigma(t)$ and $z\in C_\sigma(u)$. For each $i\in I$ and each choice of weights in~\eqref{weights}, $y$ and $z$ satisfy the same strict linear inequality. Hence so does $(1-\lambda)y+\lambda z$. Its coordinates lie in the required open chords because both endpoints in~\eqref{motion} are affine in $t$. This proves~\eqref{interp}. Taking $t=u$ gives convexity.
\end{proof}

\subsection{Forgetting one height}\label{deletion}

For this subsection we fix some $t\in[-1,1]$ and $i\in I$. We want to describe which choices of the other $n-1$ heights can be completed by a height $y_i$ with a prescribed sign. We write
\[
  \pi_i:\R^n\longrightarrow\R^{n-1},\qquad y\longmapsto y_{-i}:=(y_j)_{j\ne i},
\]
for the function that drops the $i$-th coordinate. Deleting point $i$ leaves the projected hull $P$ unchanged, since $x_i$ is not a vertex of $P$ and the remaining signs are then indexed by $I\setminus\{i\}$. We fix a choice $\tau\in\{+,-\}^{I\setminus\{i\}}$ of these signs.

To determine the sign at $j$ after deleting point $i$, we compare $y_j$ with the heights in the interval
\[
  H_j^{(-i)}(y_{-i}) :=\{s\in\R:(x_j,s)\in\conv\{(x_k,y_k):k\notin\{i,j\}\}\}, \qquad j\in I\setminus\{i\}.
\]
We write $C^{(-i)}_\tau(t)\subseteq\R^{n-1}$ for the set of height vectors $y_{-i}$ that put the remaining $n-1$ points in the interior of $K_t$ and in convex position with signs $\tau$. We determine these signs using only the remaining points. More precisely, $y_{-i}$ belongs to $C^{(-i)}_\tau(t)$ if and only if $y_j\in\operatorname{int}K_t(x_j)$ for every $j\ne i$ and, for each $j\in I\setminus\{i\}$,
\[
  \begin{cases}
    y_j>\max H_j^{(-i)}(y_{-i}) &\text{if }\tau_j=+,\\
    y_j<\min H_j^{(-i)}(y_{-i}) &\text{if }\tau_j=-.
  \end{cases}
\]
When all $n$ points are present, we write $C_{\tau,+}(t)$ and $C_{\tau,-}(t)$ for the two sets $C_\sigma(t)\subseteq\R^n$ obtained by extending $\tau$ with sign $+$ or $-$ at $i$, respectively. In these sets we compare each $y_j$, $j\in I\setminus\{i\}$, with the heights in $H_j(y)$, which may also depend on $y_i$.

\begin{lemma}\label{forget}
All the sets $C_\sigma(t)$ are non-empty. Further, for every $i\in I$ and every choice $\tau$ of the remaining signs we have
\begin{equation}\label{delete}
  \pi_i C_{\tau,+}(t)=\pi_i C_{\tau,-}(t)=C^{(-i)}_\tau(t).
\end{equation}
\end{lemma}

\begin{proof}
For every $j\in I\setminus\{i\}$ we have
\[
  \varnothing\ne H_j^{(-i)}(y_{-i})\subseteq H_j(y).
\]
Indeed, $x_j$ is still a convex combination of the other projections after we delete $x_i$, since the vertices of $P$ are all still present. Deleting point $i$ simply restricts the combinations in~\eqref{weights} for $x_j$ to those in which $x_i$ has weight zero. Thus a height $y_j$ above or below the full interval remains on the same side of the smaller interval. This proves
\[
  \pi_i C_{\tau,+}(t)\subseteq C^{(-i)}_\tau(t) \qquad\text{and}\qquad \pi_i C_{\tau,-}(t)\subseteq C^{(-i)}_\tau(t).
\]

Conversely, fix $y_{-i}\in C^{(-i)}_\tau(t)$ and put
\[
  Q:=\conv\{(x_j,y_j):j\ne i\},\qquad [a,b]:=\{s\in\R:(x_i,s)\in Q\}.
\]
The interval $[a,b]$ is non-empty since $\pi Q=P$ and $x_i\in P$. Moreover, $Q\subseteq\operatorname{int}K_t$ by convexity of $\operatorname{int}K_t$. We will show that we can choose $y_i$ just above $b$ to obtain $y\in C_{\tau,+}(t)$ or just below $a$ to obtain $y\in C_{\tau,-}(t)$. In both cases the other $n-1$ heights remain fixed (see Figure~\ref{fig:insert}).

\begin{figure}[!tb]
  \centering
  \begin{tikzpicture}[illustration,x=1.025cm,y=1.14cm]
    \foreach \h/\sgn/\lab in {0/1/{Insert above},5/0/{Section over $x_i$},10/-1/{Insert below}}{
      \begin{scope}[shift={(\h,0)}]
        \path[body,fill=ink!7] (-2,0)--(-1.1,1.05)--(2,.2)--(.85,-.95)--cycle;
        \draw[guide] (0,-1.62)--(0,1.65);
        \draw[ink,line width=1.55pt] (0,-.66667)--(0,.74839);
        \ifnum\sgn=1
          \path[draw=sea,line width=1pt,fill=sea!16] (-1.1,1.05)--(0,1.30)--(2,.2)--cycle;
          \draw[arr,sea] (0,.81)--(0,1.23);
        \filldraw[pt,fill=sea] (0,1.30) circle (2.65pt) node[right=1pt,sea] {$+$};
      \fi
      \ifnum\sgn=-1
        \path[draw=clay,line width=1pt,fill=clay!16] (-2,0)--(0,-1.32)--(.85,-.95)--cycle;
        \draw[arr,clay] (0,-.74)--(0,-1.23);
      \filldraw[pt,fill=clay] (0,-1.32) circle (2.65pt) node[right=1pt,clay] {$-$};
    \fi
    \foreach \z/\w in {-2/0,-1.1/1.05,2/.2,.85/-.95} \filldraw[pt] (\z,\w) circle (2.35pt);
  \foreach \w in {-.66667,.74839} \draw[ink,fill=white,line width=.75pt] (0,\w) circle (1.7pt);
  \node at (0,-1.88) {\lab};
\end{scope}
}
\end{tikzpicture}
  \caption{In the middle panel the open circles mark the endpoints of the section over $x_i$. Starting at either circle, move a little outwards. In both cases all four old vertices remain vertices.}
  \label{fig:insert}
\end{figure}
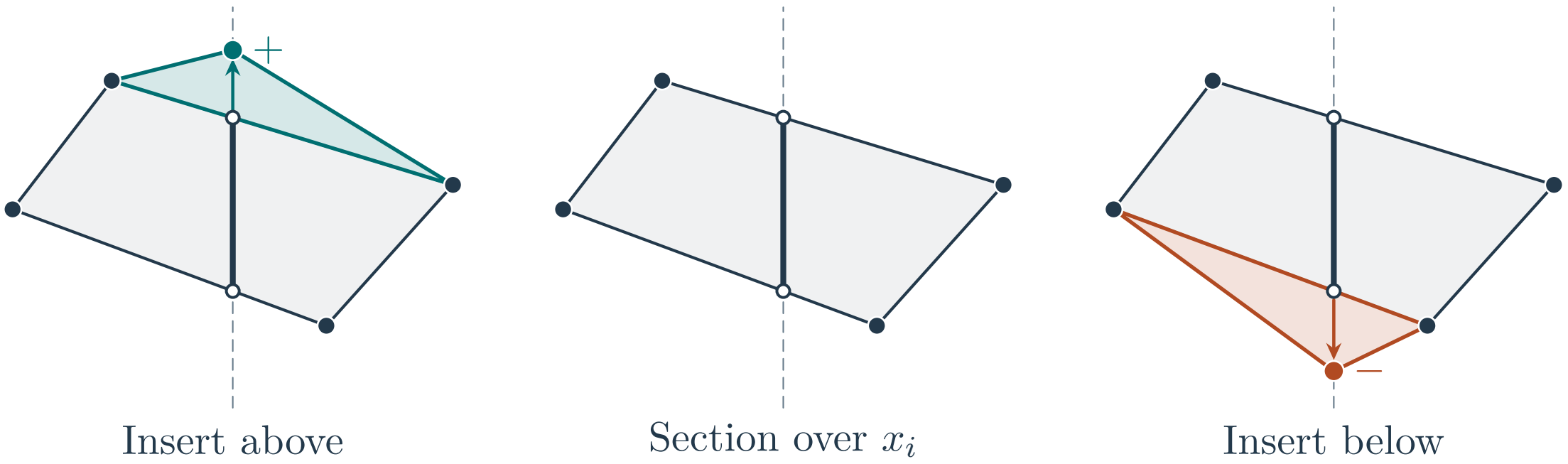

First set $y_i=b$ or $y_i=a$. In either case
\[
  \conv\bigl(Q\cup\{(x_i,y_i)\}\bigr)=Q.
\]
The original $n-1$ points were in convex position, so each of them is still a vertex of the unchanged hull $Q$. The point $(x_i,y_i)$ that we have just inserted is distinct from each of these vertices, since the projections are distinct. Thus, for each $j\in I\setminus\{i\}$,
\[
  y_j\notin H_j(y) \qquad\text{and}\qquad H_j^{(-i)}(y_{-i})\subseteq H_j(y).
\]
If $y_j$ lies above the non-empty interval $H_j^{(-i)}(y_{-i})$, it cannot lie below $H_j(y)$, which contains that interval. Since it does not belong to $H_j(y)$ either, it must lie above $H_j(y)$. The same argument applies when $y_j$ lies below $H_j^{(-i)}(y_{-i})$. Thus the signs at all $j\in I\setminus\{i\}$ are still those prescribed by $\tau$.

By the proof of Lemma~\ref{signsets}, these signs remain unchanged under sufficiently small perturbations of $y_i$. Both $a$ and $b$ lie in $\operatorname{int}K_t(x_i)$, so we can move $(x_i,b)$ slightly upwards or $(x_i,a)$ slightly downwards without leaving $K_t$. Since $H_i(y)=[a,b]$ independently of $y_i$, we obtain for all sufficiently small $\varepsilon>0$
\[
  y_i=b+\varepsilon\quad\Longrightarrow\quad y\in C_{\tau,+}(t), \qquad y_i=a-\varepsilon\quad\Longrightarrow\quad y\in C_{\tau,-}(t).
\]
This proves the reverse inclusions in~\eqref{delete}.

Finally, choose arbitrary heights in the open chords above the vertices of $P$. The resulting points are in convex position because their projections are vertices of $P$. Insert the remaining points one at a time by the construction above, each with its prescribed sign. The projected hull stays equal to $P$ throughout, so the construction applies at every step. This proves that every $C_\sigma(t)$ is non-empty.
\end{proof}

\section{Adding the volumes}\label{adding}

A reflection in $e^\perp$ reverses all signs, so although $W(-1)=W(1)$, the individual volumes $|C_\sigma(-1)|$ and $|C_\sigma(1)|$ may differ. Naively applying Brunn--Minkowski separately to each sign class in~\eqref{interp} would yield
\[
  W(0)\geq\sum_\sigma \left(\frac{|C_\sigma(-1)|^{1/n}+|C_\sigma(1)|^{1/n}}{2}\right)^n.
\]
By convexity of $x\mapsto x^n$ on $[0,\infty)$, the right-hand side is at most $W(1)$ and may be strictly smaller. We therefore seek a different Brunn--Minkowski type inequality for the sum of the volumes.

\subsection{A Brunn--Minkowski inequality for the sum}\label{summed}

Let $n\geq2$ and $I\subseteq\{1,\ldots,n\}$. For each $\sigma\in\{+,-\}^I$ let $A_\sigma,B_\sigma$ be arbitrary non-empty bounded open convex sets in $\R^n$. For $h\in[0,1]$ we put
\[
  M_\sigma(h):=(1-h)A_\sigma+hB_\sigma,\qquad F(h):=\sum_{\sigma\in\{+,-\}^I}|M_\sigma(h)|.
\]
We will apply the following lemma with $A_\sigma=C_\sigma(t)$ and $B_\sigma=C_\sigma(u)$. In this case $F(0)=W(t)$ and $F(1)=W(u)$, and Lemma~\ref{forget} gives the required equalities of projections.

\begin{lemma}\label{families}
Suppose that, for every $i\in I$, changing just the sign of $\sigma$ at  position $i$ leaves both $\pi_i A_\sigma$ and $\pi_i B_\sigma$ unchanged. Then
\begin{equation}\label{familybm}
  F(h)^{1/n}\geq (1-h)F(0)^{1/n}+hF(1)^{1/n}, \qquad 0\leq h\leq1 .
\end{equation}
In particular, $F(1/2)^2\geq F(0)F(1)$.
\end{lemma}

\begin{proof}
We will induct on the number of signs.

If $I=\varnothing$, there is only one sign vector $\sigma$, namely the empty sign vector. Thus each family consists of a single convex set, say $A$ and $B$, and the claim reduces to
\[
  |(1-h)A+hB|^{1/n} \geq (1-h)|A|^{1/n}+h|B|^{1/n},
\]
which is precisely the Brunn--Minkowski inequality (Lemma~\ref{bm}).

If $I$ is not empty, we can fix some $i\in I$. Let $\e_i$ be the $i$-th coordinate vector and put $J_i(r)=[0,r]\e_i$ for $r\geq0$. For a bounded open convex set $A$, adding $J_i(r)$ lengthens each non-empty section parallel to $\e_i$ by $r$. Hence, by Fubini's theorem,
\begin{equation}\label{growth}
  |A+J_i(r)|=|A|+r|\pi_i A|.
\end{equation}

\begin{figure}[!b]
  \centering
  \begin{tikzpicture}[illustration,x=1.36cm,y=1.13cm]
    \foreach \h/\col/\name in {0/sea/{M_{\tau,+}(h)},5.4/clay/{M_{\tau,-}(h)}}{
      \begin{scope}[shift={(\h,0)}]
        \ifdim\h pt=0pt
          \def\roof{(0,.65)--(1,1.82)--(3.2,1.35)--(4,.8)}
          \def\bottomedge{(2.6,.15)--(.9,.22)--(0,.65)}
          \def\raised{(0,1.27)--(1,2.44)--(3.2,1.97)--(4,1.42)}
          \def\roofheight{1.60636}
          \def\leftend{1.27}\def\rightend{1.42}
        \else
          \def\roof{(0,.4)--(2.4,1.43)--(4,1.26)}
          \def\bottomedge{(3.3,.24)--(1.3,.12)--(0,.4)}
          \def\raised{(0,1.02)--(2.4,2.05)--(4,1.88)}
          \def\roofheight{1.25833}
          \def\leftend{1.02}\def\rightend{1.88}
        \fi
        \draw[guide] (0,-.25)--(0,\leftend) (4,-.25)--(4,\rightend);
        \path[draw=\col,fill=\col!17,line width=.85pt] \raised--(4,\rightend-.62)--\bottomedge--cycle;
        \draw[ink,fill=white,line width=.85pt] \roof--\bottomedge--cycle;
        \node at (2,.77) {$\name$};
        \draw[<->,>=Stealth,ink,thin] (2,\roofheight)--(2,\roofheight+.62) node[midway,right] {$r$};
        \draw[ink,line width=1.3pt] (0,-.23)--(4,-.23);
      \end{scope}
    }
  \end{tikzpicture}
  \caption{Two sets with the same projection, shown underneath each set. Adding the same vertical segment to both gives the two shaded regions of equal volume.}
  \label{fig:gain}
\end{figure}
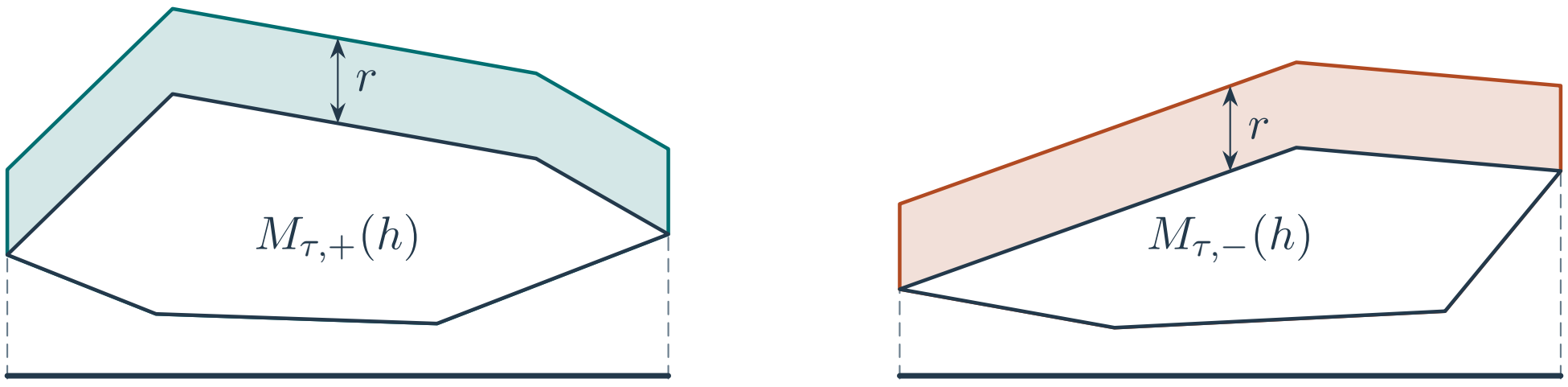

We split the sets $M_\sigma(h)$ into two groups according to the sign at $i$. The $+$ group consists of the sets with $\sigma_i=+$, and the $-$ group of those with $\sigma_i=-$. For $h\in[0,1]$ and $r\geq0$, let $f_+(h,r)$ and $f_-(h,r)$ be the sums of the volumes in the respective groups after adding $J_i(r)$ to each set. Thus
\[
  f_+(h,r):= \sum_{\substack{\sigma\in\{+,-\}^I\\ \sigma_i=+}} |M_\sigma(h)+J_i(r)|, \qquad f_-(h,r):= \sum_{\substack{\sigma\in\{+,-\}^I\\ \sigma_i=-}} |M_\sigma(h)+J_i(r)|.
\]
We will now show that $f_+^{1/n}$ and $f_-^{1/n}$ are jointly concave in $(h,r)$. Take $u,v\in[0,1]$ and $r,s\geq0$. For the $+$ group we fix $\sigma_i=+$ and apply the induction hypothesis to the two families
\[
  \widetilde A_\sigma:=M_\sigma(u)+J_i(r),\qquad \widetilde B_\sigma:=M_\sigma(v)+J_i(s).
\]
There are now only $|I|-1$ signs to choose. For every $j\in I\setminus\{i\}$, changing the sign at $j$ leaves $\pi_j A_\sigma$ and $\pi_j B_\sigma$ unchanged. Since $\pi_j$ is linear, the same holds for $\pi_j\widetilde A_\sigma$ and $\pi_j\widetilde B_\sigma$. Applying~\eqref{familybm} with $h$ replaced by $\lambda\in[0,1]$, we get
\[
\begin{aligned}
  &(1-\lambda)f_+(u,r)^{1/n}+\lambda f_+(v,s)^{1/n}\\
  &\qquad\leq \left(\sum_{\sigma_i=+} \left|(1-\lambda)\big(M_\sigma(u)+J_i(r)\big) +\lambda\big(M_\sigma(v)+J_i(s)\big)\right| \right)^{1/n}.
\end{aligned}
\]
Then, using that for a convex set $S$ and $a,b\geq0 $ it holds that $aS+bS=(a+b)S$, we obtain
\begin{align*}
(1-\lambda) M_\sigma(u) + \lambda M_\sigma(v) &= (1-\lambda)(1-u)A_\sigma + (1-\lambda)u B_\sigma +  \lambda (1-v) A_\sigma + \lambda v B_\sigma \\
&= ((1-\lambda)(1-u) + \lambda (1-v)) A_{\sigma} +  ((1-\lambda)u + \lambda v ) B_\sigma \\
&= (1-(1-\lambda)u-\lambda v) A_{\sigma} +  ((1-\lambda)u + \lambda v ) B_\sigma \\
&= M_\sigma((1-\lambda)u+\lambda v).
\end{align*}  Then we can use this identity to further compute
\[
\begin{aligned}
&\left(  \sum_{\substack{\sigma\in\{+,-\}^I\\ \sigma_i=+}} \left|(1-\lambda)\big(M_\sigma(u)+J_i(r)\big) +\lambda\big(M_\sigma(v)+J_i(s)\big)\right| \right)^{1/n}\\
  &= \left(\sum_{\substack{\sigma\in\{+,-\}^I\\ \sigma_i=+}} \left|M_\sigma((1-\lambda)u+\lambda v)+J_i\big((1-\lambda)r+\lambda s\big)\right| \right)^{1/n}\\[4pt]
&=f_+\big((1-\lambda)u+\lambda v,(1-\lambda)r+\lambda s\big)^{1/n}.
\end{aligned}
\]
This proves that $f_+^{1/n}$ is jointly concave in $(h,r)$. The proof for $f_-^{1/n}$ is analogous.

For every choice of the remaining signs $\tau$, the two sets $M_{\tau,+}(h)$ and $M_{\tau,-}(h)$ have the same projection under $\pi_i$, since
\[
  \pi_i M_\sigma(h)=(1-h)\pi_i A_\sigma+h\pi_i B_\sigma
\]
is unchanged when we reverse the sign at $i$. By~\eqref{growth}, adding $J_i(r)$ to both sets therefore increases their volumes by the same amount (Figure~\ref{fig:gain}). Summing over $\tau$ gives
\[
  f_\pm(h,r)=f_\pm(h,0)+r q(h),\qquad q(h):=\sum_{\sigma_i=+}|\pi_i M_\sigma(h)| =\sum_{\sigma_i=-}|\pi_i M_\sigma(h)|>0.
\]

We now fix an $\varepsilon>0$. We give length $r$ to the $+$ group and $\varepsilon-r$ to the $-$ group. The total
\[
  H(h):=F(h)+\varepsilon q(h) =f_+(h,r)+f_-(h,\varepsilon-r)
\]
is independent of $r\in [0,\varepsilon]$. As $r$ runs from $0$ to $\varepsilon$, the proportion contributed by the $+$ group runs through the interval
\[
  \left[\frac{f_+(h,0)}{H(h)},\frac{f_+(h,\varepsilon)}{H(h)}\right],
\]
which has positive length since $q(h)>0$. We claim that both endpoints depend continuously on $h$. Indeed, for fixed $\sigma$ and $r\geq0$, the closure of $M_\sigma(h)+J_i(r)$ is
\[
  (1-h)\overline{A_\sigma}+h\overline{B_\sigma}+J_i(r).
\]
For any $a\in\overline{A_\sigma}$, $b\in\overline{B_\sigma}$ and $z\in J_i(r)$, the points $(1-h)a+hb+z$ and $(1-h')a+h'b+z$ are at distance $|h-h'|\,\|a-b\|$ from one another. Since $A_\sigma$ and $B_\sigma$ are bounded, this distance tends to zero uniformly in $a,b,z$ as $h'\to h$. Thus the closures vary continuously in the Hausdorff metric. Taking closures does not change the volumes, so Lemma~\ref{volcont} gives continuity of $f_+(h,r)$ and $f_-(h,r)$ in $h$. The same holds for $H(h)=f_+(h,0)+f_-(h,\varepsilon)$ and hence for both endpoints of the interval. Any proportion $\alpha$ in its interior is therefore still available for all nearby parameters (see Figure~\ref{fig:shares}).

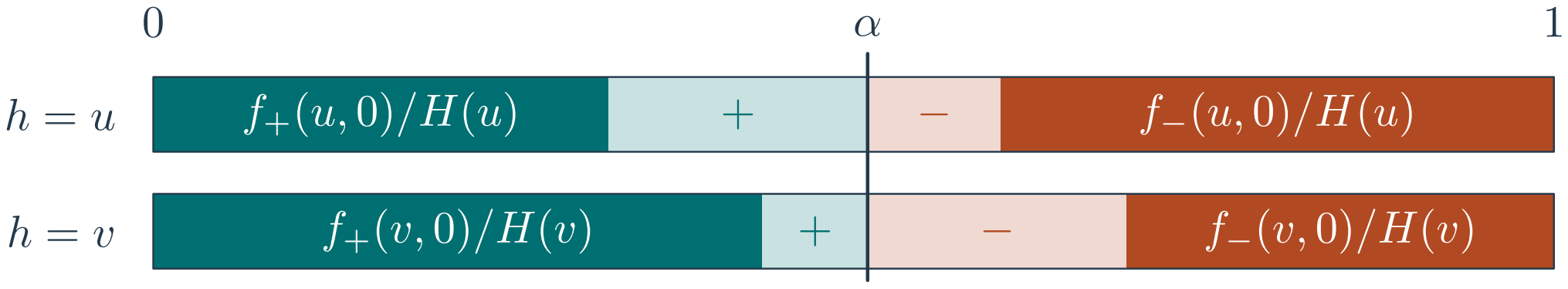
\begin{figure}[!b]
  \centering
  \begin{tikzpicture}[illustration,x=1.20cm,y=1cm]
    \foreach \y/\t/\lo/\hi in {1/u/3.25/6.05,0/v/4.35/6.95}{
      \node[left=5pt] at (0,\y) {$h=\t$};
      \fill[sea] (0,\y-.32) rectangle (\lo,\y+.32);
      \fill[sea!21] (\lo,\y-.32) rectangle (5.1,\y+.32);
      \fill[clay!21] (5.1,\y-.32) rectangle (\hi,\y+.32);
      \fill[clay] (\hi,\y-.32) rectangle (10,\y+.32);
      \draw[ink,line width=.45pt] (0,\y-.32) rectangle (10,\y+.32);
      \node[white] at (.5*\lo,\y) {$f_+(\t,0)/H(\t)$};
      \node[white] at (5+.5*\hi,\y) {$f_-(\t,0)/H(\t)$};
      \node[sea] at (.5*\lo+2.55,\y) {$+$};
      \node[clay] at (2.55+.5*\hi,\y) {$-$};
    }
    \draw[ink,line width=.85pt] (5.1,-.42)--(5.1,1.52) node[above] {$\alpha$};
    \node[above] at (0,1.52) {$0$};
    \node[above] at (10,1.52) {$1$};
  \end{tikzpicture}
  \caption{Each row shows the two groups as fractions of the enlarged total $H(h)$. The dark parts show the original volumes and the pale parts the gains. The dividing line can move anywhere in the pale interval. For nearby $u$ and $v$ these intervals overlap, so we can choose the same proportion $\alpha$ in both rows.}
  \label{fig:shares}
\end{figure}

We take $u,v$ sufficiently close to $h$. We can choose lengths $r_u,r_v\in[0,\varepsilon]$ such that
\[
  f_+(u,r_u)=\alpha H(u) \qquad\text{and}\qquad f_+(v,r_v)=\alpha H(v).
\]
We can now interpolate both the parameter and the lengths. That is, for $0\leq\lambda\leq1$, put
\[
  w=(1-\lambda)u+\lambda v, \qquad r_w=(1-\lambda)r_u+\lambda r_v.
\]
At $w$ we give length $r_w$ to the $+$ group and length
\[
  \varepsilon-r_w =(1-\lambda)(\varepsilon-r_u)+\lambda(\varepsilon-r_v)
\]
to the $-$ group. The proportions at $w$ may of course differ from $\alpha$ and $1-\alpha$. What matters is that the total is independent of the split, so that
\[
  H(w)=f_+(w,r_w)+f_-(w,\varepsilon-r_w).
\]
By joint concavity of $f_+^{1/n}$, we have
\begin{equation*}
  f_+(w,r_w)^{1/n} \geq (1-\lambda)f_+(u,r_u)^{1/n} +\lambda f_+(v,r_v)^{1/n} =\alpha^{1/n}\big((1-\lambda)H(u)^{1/n} +\lambda H(v)^{1/n}\big).
\end{equation*}
For the $-$ group we obtain the same bound with $1-\alpha$ in place of $\alpha$. Raising both inequalities to the $n$-th power and adding yields
\[
  H(w)\geq \big((1-\lambda)H(u)^{1/n}+\lambda H(v)^{1/n}\big)^n.
\]
Thus $H^{1/n}$ is locally concave. To see that it is concave on $[0,1]$, fix $0\leq a<b\leq1$ and let $\ell$ be the affine function that agrees with $H^{1/n}$ at $a$ and $b$. We need to show that $g:=H^{1/n}-\ell$ is non-negative on $[a,b]$.

Suppose otherwise. Since $g$ is continuous and $g(a)=g(b)=0$, it attains a negative minimum in $(a,b)$. Let $x$ be the leftmost point where it attains this minimum. Subtracting an affine function preserves local concavity, so for sufficiently small $\delta>0$,
\[
  g(x)\geq\frac{g(x-\delta)+g(x+\delta)}{2}.
\]
But $g(x-\delta)>g(x)$ by our choice of $x$, and $g(x+\delta)\geq g(x)$ by minimality. This is a contradiction. Hence $H^{1/n}$ lies above the chord joining its values at $a$ and $b$, as required.

Letting $\varepsilon\downarrow0$ gives~\eqref{familybm}. The last claim of the lemma follows by the arithmetic-geometric mean inequality.
\end{proof}

\subsection{The pointwise inequality}\label{pointwiseproof}

We now finally have all the tools available so that the proof of Lemma~\ref{pointwise} is quite short.
\begin{proof}[Proof of Lemma~\ref{pointwise}]
We fix distinct projections $x_1,\ldots,x_n\in D$ as in Section~\ref{signs}. By Lemmas~\ref{signsets} and~\ref{forget}, the two families $C_\sigma(t)$ and $C_\sigma(u)$ satisfy the assumptions of Lemma~\ref{families}. Applying~\eqref{interp} and then~\eqref{familybm}, we obtain, for $0\leq\lambda\leq1$,
\[
  W\big((1-\lambda)t+\lambda u\big)^{1/n} \geq \left(\sum_\sigma |(1-\lambda)C_\sigma(t)+\lambda C_\sigma(u)|\right)^{1/n} \geq (1-\lambda)W(t)^{1/n}+\lambda W(u)^{1/n}.
\]
Thus for each fixed tuple of projections, $W^{1/n}$ is concave. It is also even, that is, $W(-t)^{1/n}=W(t)^{1/n}$ for every $t\in[-1,1]$. Indeed, reflection in $e^\perp$ sends $y$ to $-y$, reverses all signs and preserves volume, so that $W(-t)=W(t)$. Applying concavity with $u=-t$ and $\lambda=1/2$ yields
\[
  W(0)^{1/n}\geq\frac{W(t)^{1/n}+W(-t)^{1/n}}{2}=W(t)^{1/n}.
\]
Hence $W(0)\geq W(t)$ for all $-1\leq t\leq1$.
\end{proof}

\section{Strictness and the passage to the ball}\label{strict}

\subsection{From \texorpdfstring{$n-1$}{n-1} to \texorpdfstring{$n$}{n} points}

In Section~\ref{pointwiseproof} we used the fact that the two projections in~\eqref{delete} agree. We now use the description of their common value to relate the volumes for $n$ and $n-1$ points.

As done before, we fix distinct $x_1,\ldots,x_n\in D$ and let $i\in I$. Using the notation of Section~\ref{signs} for both sample sizes, we put
\[
  W(t)=W(t;x_1,\ldots,x_n),\qquad U(t):=W(t;x_1,\ldots,x_{i-1},x_{i+1},\ldots,x_n).
\]
Thus $W(t)$ is the $n$-dimensional volume of the height vectors giving convex position for all $n$ points in the interior of $K_t$, whereas $U(t)$ is the $(n-1)$-dimensional volume of the vectors $(y_j)_{j\ne i}$ for which the remaining points $(x_j,y_j)$ lie in the interior of $K_t$ and are in convex position. By Lemma~\ref{forget} and the decomposition~\eqref{sum} for $n-1$ points,
\[
  \sum_\tau|\pi_i C_{\tau,+}(t)|=\sum_\tau|\pi_i C_{\tau,-}(t)| =\sum_\tau|C^{(-i)}_\tau(t)|=U(t),
\]
where $\tau$ ranges over $\{+,-\}^{I\setminus\{i\}}$. By~\eqref{growth}, adding $J_i(s)=[0,s]\e_i$ to each $C_\sigma(t)$ thus increases the sum of the volumes in the $+$ group by $sU(t)$ and the sum in the $-$ group by the same amount. Adding the two sums gives
\begin{equation}\label{G}
  \sum_\sigma |C_\sigma(t)+J_i(s)|=W(t)+2sU(t),\qquad s\geq0.
\end{equation}
Note that the enlarged sets may overlap or extend beyond the chords.

The next lemma shows how to lift the argument from $n-1$ to $n$ points. Suppose that, with point $i$ omitted, moving the chords from $t=1/2$ to $t=0$ strictly increases the volume of the height vectors giving convex position. Then, with point $i$ included, moving the chords from $t=1$ to $t=0$ also gives a strict increase.

The proof compares the sets at $t=0$ and $t=1$ by taking midpoints. By~\eqref{interp}, the midpoint of $y\in C_\sigma(0)$ and $z\in C_\sigma(1)$ lies in $C_\sigma(1/2)$. If we now increase $y_i$ by $s$ while keeping $z$ fixed, the $i$-th coordinate of the midpoint increases by $s/2$. This explains why we will compare the gain in volume from adding $J_i(s)$ at $t=0$ with the gain from adding $J_i(s/2)$ at $t=1/2$. By~\eqref{G} these gains, summed over all signs $\sigma$, are $2sU(0)$ and $sU(1/2)$, respectively.

\begin{lemma}\label{transfer}
If $U(1/2)<U(0)$, then $W(1)<W(0)$.
\end{lemma}

\begin{proof}
By Lemma~\ref{pointwise}, it holds that $W(1)\leq W(0)$. We will show that equality forces $U(1/2)\geq U(0)$. Suppose then that $W(1)=W(0)=A$. We have $A>0$ since each $C_\sigma(0)$ is open and non-empty by Lemmas~\ref{signsets} and~\ref{forget}. Concavity of $W^{1/n}$ yields us
\[
  W(1/2)^{1/n}\geq \frac{W(0)^{1/n}+W(1)^{1/n}}{2}=A^{1/n}.
\]
Since $W(1/2)\leq W(0)$, we also have $W(1/2)=A$.

For the following we fix some $s>0$. We apply Lemma~\ref{families} to the two families
\[
  A_\sigma:=C_\sigma(0)+J_i(s),\qquad B_\sigma:=C_\sigma(1), \qquad \sigma\in\{+,-\}^I.
\]
Indeed, for each $j\in I$ we have $\pi_j A_\sigma=\pi_j C_\sigma(0)+\pi_j J_i(s)$. By Lemma~\ref{forget}, changing the sign at $j$ therefore leaves both $\pi_j A_\sigma$ and $\pi_j B_\sigma$ unchanged. In the notation of Lemma~\ref{families}, \eqref{G} gives
\[
  F(0)=W(0)+2sU(0)=A+2sU(0),\qquad F(1)=W(1)=A.
\]
To bound $F(1/2)$, observe that for each $\sigma$ we have
\[
  M_\sigma(1/2) =\frac{C_\sigma(0)+C_\sigma(1)}{2}+J_i(s/2) \ \subseteq\ C_\sigma(1/2)+J_i(s/2)
\]
by~\eqref{interp}. Summing the volumes and applying~\eqref{G} with $t=1/2$ and added length $s/2$ gives
\[
  F(1/2)\leq\sum_\sigma|C_\sigma(1/2)+J_i(s/2)| =A+sU(1/2).
\]
We can now apply the last claim of Lemma~\ref{families} to get
\[
  \bigl(A+sU(1/2)\bigr)^2 \geq F(1/2)^2\geq F(0)F(1)=\bigl(A+2sU(0)\bigr)A.
\]
Subtracting $A^2$ and dividing by $2As$ gives
\[
  U(1/2)+\frac{s}{2A}U(1/2)^2\geq U(0).
\]
Finally, we can let $s\downarrow0$ to obtain $U(1/2)\geq U(0)$, as required.
\end{proof}

\subsection{Proof of Proposition~\ref{steiner}}

By Lemma~\ref{pointwise}, $W(1)\leq W(0)$ for every tuple of distinct projections in $D$. Integrating this inequality over $D^n$ and using~\eqref{fubini}, we obtain
\[
  p_n(K)=\frac{1}{V^n}\int_{D^n} W(1)\,dx_1\cdots dx_n \leq\frac{1}{V^n}\int_{D^n} W(0)\,dx_1\cdots dx_n=p_n(S_eK).
\]
The equality case for affine $c$ was already established in Section~\ref{steinerdef}.

Suppose now that $c$ is not affine on $D$. We prove $p_n(K)<p_n(K_0)$ by induction on $n$, starting with Lemma~\ref{basecase} for $n=d+2$. Let thus $n>d+2$ and suppose that the strict inequality holds for $n-1$ points in every convex body whose midpoint function is not affine. By~\eqref{motion}, the chord of $K_{1/2}$ above $x$ has midpoint height $c(x)/2$ and length $2w(x)$. The function $c/2$ cannot be affine on $D$, since otherwise so would $c$. Centring these chords gives exactly $K_0$. Applying the induction hypothesis to $K_{1/2}$ therefore gives us
\[
  p_{n-1}(K_{1/2})<p_{n-1}(K_0).
\]

For fixed distinct $x_1,\ldots,x_{n-1}\in D$, let $U(t)=W(t;x_1,\ldots,x_{n-1})$, as in the preceding subsection with $i=n$. Applying~\eqref{fubini} to these two probabilities we obtain
\[
  \int_{D^{n-1}}\bigl(U(0)-U(1/2)\bigr)\,dx_1\cdots dx_{n-1} =V^{n-1}\bigl(p_{n-1}(K_0)-p_{n-1}(K_{1/2})\bigr)>0.
\]
Hence the set of tuples $(x_1,\ldots,x_{n-1})$ for which $U(1/2)<U(0)$ has positive measure.

Almost every such tuple consists of distinct points and affinely spans $e^\perp$. Indeed, for each pair of indices the tuples in which the two corresponding points coincide form a null set. Also, for each $2\leq j\leq d$ the affine span of $x_1,\ldots,x_{j-1}$ has dimension at most $j-2<d-1$. For fixed $x_1,\ldots,x_{j-1}$ the set of $x_j$ in this span therefore has measure zero in $e^\perp$. By Fubini's theorem the first $d$ points are thus affinely independent for almost every tuple.

We fix such a tuple with $U(1/2)<U(0)$. Since $D$ is convex, the hull $\conv\{x_1,\ldots,x_{n-1}\}$ lies in $D$. It has non-empty interior in $e^\perp$ because the first $d$ points are affinely independent. Choose any $x_n$ in this interior distinct from the previous points. Then $n\in I$, and the volume $U(t)$ obtained by omitting $x_n$ is independent of our choice of $x_n$. Lemma~\ref{transfer} with $i=n$ therefore gives $W(1)<W(0)$ for every such choice. The set of possible $x_n$ has positive $(d-1)$-dimensional volume, so by Fubini's theorem $W(1)<W(0)$ on a set of $n$-tuples of positive measure. Since $W(1)\leq W(0)$ for every tuple of distinct projections, integrating gives $p_n(K)<p_n(S_eK)$ by~\eqref{fubini}. \qed

\subsection{Proof of Theorem~\ref{main}}\label{global}

By translating and scaling $K$ we may assume that $0\in\operatorname{int}K$ and $|K|=|\mathbb B_d|$. By Lemma~\ref{ballapprox}, there is a sequence of convex bodies $H_j$, each obtained from $K$ by finitely many Steiner symmetrizations, converging in the Hausdorff metric to a ball. Since $|H_j|=|\mathbb B_d|$ for every $j$, the limiting ball has radius one by Lemma~\ref{volcont}. We denote it by $z+\mathbb B_d$ for some $z\in\mathbb R^d$.

We first show that $p_n(H_j)\to p_n(\mathbb B_d)$. To see this, choose $\varepsilon_j\downarrow0$ with $H_j\subseteq z+(1+\varepsilon_j)\mathbb B_d$ and pick $n$ independent uniform points in this larger ball. By affine invariance the probability that they are in convex position is $p_n(\mathbb B_d)$. Conditional on all $n$ points falling in $H_j$, they are independent and uniform in $H_j$, so this probability becomes $p_n(H_j)$. The claim follows since the conditioning event has probability $(1+\varepsilon_j)^{-dn}\to1$. Thus, by Proposition~\ref{steiner},
\[
  p_n(K)\leq p_n(H_j)\longrightarrow p_n(\mathbb B_d).
\]

For the equality case we adapt the argument in Groemer~\cite[proof of Lemma~2]{Gr}. Suppose now that $p_n(K)=p_n(\mathbb B_d)$. Fix $j$ and consider any one of the symmetrizations $L\mapsto S_uL$ leading from $K$ to $H_j$. By Proposition~\ref{steiner} and the bound just proved,
\[
  p_n(K)\leq p_n(L)\leq p_n(S_uL)\leq p_n(H_j) \leq p_n(\mathbb B_d)=p_n(K).
\]
Thus $p_n(L)=p_n(S_uL)$. By Proposition~\ref{steiner}, the midpoints of the chords of $L$ parallel to $u$ that meet the interior of $L$ lie in a common affine hyperplane. Hence the nonsingular affine map constructed in Section~\ref{steinerdef} takes $L$ onto $S_uL$. Composing these maps along the sequence of symmetrizations from $K$ to $H_j$, we obtain
\[
  H_j=A_jK+b_j
\]
for some nonsingular $d\times d$ matrix $A_j$ and some $b_j\in\R^d$.

We now choose some $r>0$ with $r\mathbb B_d\subseteq K$. Since $H_j$ converges in the Hausdorff metric, there is an $R>0$ such that $H_j\subseteq R\mathbb B_d$ for all $j$. For every unit vector $v$, both $b_j$ and $b_j+rA_jv$ belong to $H_j$. Hence $\|b_j\|\leq R$ and $\|A_jv\|\leq 2R/r$. Looking at a subsequence, we may therefore assume that $A_j\to A$ and $b_j\to b$.

Since $K$ is bounded, the maps $x\mapsto A_jx+b_j$ converge uniformly on $K$ to $x\mapsto Ax+b$. Pairing the images of each $x\in K$ under these two maps shows that the Hausdorff distance between $H_j$ and $AK+b$ is at most
\[
  \sup_{x\in K}\|A_jx+b_j-(Ax+b)\|\longrightarrow0.
\]
This yields $AK+b=z+\mathbb B_d$. Since this ball has non-empty interior, $A$ is nonsingular, and hence $K$ is an ellipsoid.

Conversely, every ellipsoid is a nonsingular affine image of $\mathbb B_d$, so equality follows from the affine invariance of $p_n$.  \qed

\section*{AI disclosure}

AI was used to obtain proof ideas and helped create this manuscript. The authors worked on finding the simplest arguments, understanding the ideas, the presentation and the writing.


\footnotesize
\begin{thebibliography}{99}

\bibitem{DAmbrosio} I.~D'Ambrosio. The probability of convex position and the number of lattice polytopes in every dimension. Preprint, 2026. \url{https://hexagonmath.org/2612.09059v1}.

\bibitem{Ba97} I.~B\'ar\'any. \href{https://doi.org/10.1515/crll.1997.484.71}{Affine perimeter and limit shape}. \emph{J. Reine Angew. Math.} \textbf{484} (1997), 71--84.

\bibitem{Ba} I.~B\'ar\'any. \href{https://doi.org/10.1214/aop/1022874826}{Sylvester's question: The probability that $n$ points are in convex position}. \emph{Ann. Probab.} \textbf{27} (1999), 2020--2034.

\bibitem{Ba01} I.~B\'ar\'any. \href{https://doi.org/10.1556/SScMath.38.2001.1-4.5}{A note on Sylvester's four-point problem}. \emph{Studia Sci. Math. Hungar.} \textbf{38} (2001), 73--77.

\bibitem{BF} I.~B\'ar\'any and Z.~F\"uredi. \href{https://doi.org/10.1007/BF00334039}{On the shape of the convex hull of random points}. \emph{Probab. Theory Related Fields} \textbf{77} (1988), 231--240.

\bibitem{BeTh} D.~Beck. \href{https://www2.karlin.mff.cuni.cz/~beckd/lectures/DISSERTATION.pdf}{\emph{Random polytopes}}. Ph.D. thesis, Charles University, Prague, 2025.

\bibitem{Be} D.~Beck. \href{https://doi.org/10.1007/s11009-026-10277-8}{On random simplex picking beyond the Blaschke problem}. \emph{Methodol. Comput. Appl. Probab.} \textbf{28} (2026), Article~53.

\bibitem{Bl} W.~Blaschke. \"Uber affine Geometrie XI. L\"osung des \quotedblbase Vierpunktproblems\textquotedblleft{} von Sylvester aus der Theorie der geometrischen Wahrscheinlichkeiten. \emph{Ber. Verh. S\"achs. Ges. Wiss. Leipzig, Math.-Phys. Kl.} \textbf{69} (1917), 436--453.

\bibitem{BR} C.~Buchta and M.~Reitzner. \href{https://doi.org/10.1515/crll.2001.050}{The convex hull of random points in a tetrahedron: Solution of Blaschke's problem and more general results}. \emph{J. Reine Angew. Math.} \textbf{536} (2001), 1--29.

\bibitem{Ef} B.~Efron. \href{https://doi.org/10.1093/biomet/52.3-4.331}{The convex hull of a random set of points}. \emph{Biometrika} \textbf{52} (1965), 331--343.

\bibitem{GHSW} O.~Giladi, H.~Huang, C.~Sch\"utt and E.~M.~Werner. \href{https://doi.org/10.1016/j.jfa.2020.108531}{Constrained convex bodies with extremal affine surface areas}. \emph{J. Funct. Anal.} \textbf{279} (2020), 108531.

\bibitem{Gr} H.~Groemer. \href{https://msp.org/pjm/1973/45-2/pjm-v45-n2-p14-p.pdf}{On some mean values associated with a randomly selected simplex in a convex set}. \emph{Pacific J. Math.} \textbf{45} (1973), 525--533.

\bibitem{Gr74} H.~Groemer. \href{https://doi.org/10.1007/BF01238645}{On the mean value of the volume of a random polytope in a convex set}. \emph{Arch. Math. (Basel)} \textbf{25} (1974), 86--90.

\bibitem{Ki} J.~F.~C.~Kingman. \href{https://doi.org/10.2307/3212110}{Random secants of a convex body}. \emph{J. Appl. Probab.} \textbf{6} (1969), 660--672.

\bibitem{Man} D.~Mannion. \href{https://doi.org/10.2307/1427809}{The volume of a tetrahedron whose vertices are chosen at random in the interior of a parent tetrahedron}. \emph{Adv. Appl. Probab.} \textbf{26} (1994), 577--596.

\bibitem{Ma} J.-F.~Marckert. \href{https://arxiv.org/abs/1511.03658}{Around Sylvester's question in the plane}. Preprint, arXiv:1511.03658 (2015).

\bibitem{MaDisk} J.-F.~Marckert. \href{https://doi.org/10.1214/16-BJPS315}{The probability that $n$ random points in a disk are in convex position}. \emph{Braz. J. Probab. Stat.} \textbf{31} (2017), 320--337.

\bibitem{MR} J.-F.~Marckert and S.~Rahmani. \href{https://doi.org/10.1112/mtk.12110}{Around Sylvester's question in the plane}. \emph{Mathematika} \textbf{67} (2021), 860--884.

\bibitem{Re} M.~Reitzner. \href{https://doi.org/10.1016/j.aim.2004.03.006}{The combinatorial structure of random polytopes}. \emph{Adv. Math.} \textbf{191} (2005), 178--208.

\bibitem{Hand} R.~Schneider. \href{https://home.mathematik.uni-freiburg.de/rschnei/Handbook.Schneider.pdf}{Discrete aspects of stochastic geometry}. In J.~E.~Goodman and J.~O'Rourke (eds.), \emph{Handbook of Discrete and Computational Geometry}, second edition. Chapman \& Hall/CRC, Boca Raton, 2004, 255--278.

\bibitem{Sch} R.~Schneider. \href{https://doi.org/10.1017/CBO9781139003858}{\emph{Convex Bodies: The Brunn--Minkowski Theory}}. Second expanded edition. Cambridge University Press, Cambridge, 2014.

\bibitem{Syl} J.~J.~Sylvester. Question 1491. \emph{The Educational Times} \textbf{17} (1864), 20.

\bibitem{Tamez} D.~Tamez. The limit law for random points in convex position. Preprint, 2026. \url{https://github.com/1Tamez1/mathematical-results}.

\bibitem{Va95} P.~Valtr. \href{https://doi.org/10.1007/BF02574070}{Probability that $n$ random points are in convex position}. \emph{Discrete Comput. Geom.} \textbf{13} (1995), 637--643.

\bibitem{Va} P.~Valtr. \href{https://doi.org/10.1007/BF01271274}{The probability that $n$ random points in a triangle are in convex position}. \emph{Combinatorica} \textbf{16} (1996), 567--573.

\bibitem{Zi} A.~Zinani. \href{https://doi.org/10.1007/s00605-002-0531-y}{The expected volume of a tetrahedron whose vertices are chosen at random in the interior of a cube}. \emph{Monatsh. Math.} \textbf{139} (2003), 341--348.

\end{thebibliography}
\end{document}